\documentclass[12pt]{amsart}

\usepackage[T1]{fontenc}
\usepackage[utf8]{inputenc}
\usepackage[english]{babel}
\usepackage[left=3.5cm, right=3.5cm]{geometry}

\usepackage[usenames,svgnames,dvipsnames]{xcolor}
\usepackage{hyperref}

\usepackage{amsmath, amsthm, amssymb, amsfonts}
\usepackage{mathrsfs}
\usepackage{mathdots}
\usepackage{enumerate} 
\usepackage{mathtools}

\newcommand{\n}{\mathfrak{n}}
\newcommand{\h}{\mathfrak{h}}

\newcommand{\tliqE}{totally left-invariant m-quasi-Einstein}

\usepackage{enumitem} 

\usepackage{graphicx}
\usepackage{tikz}
\usetikzlibrary{matrix,arrows,decorations.pathmorphing}

\usepackage[all]{xy}

\usepackage{array,booktabs}

\title{Quasi-Einstein metrics on solvmanifolds}
\author{Roberto Araujo}
\address{Sapienza Università di Roma, Piazzale A. Moro 5, 00185 Rome, Italy}
\email{roberto.araujo@uniroma1.it}

\author{Nazia Valiyakath}
\address{University of Rochester, Department of Mathematics, Rochester, USA}
\email{nvaliyak@ur.rochester.edu}

\thanks{This work was carried out in substantial part while the first-named author was a researcher at the Institute of Mathematics of the Polish Academy of Sciences (IMPAN), Warsaw, Poland.}

\numberwithin{equation}{section}

\newtheorem{thm}{Theorem}[section]
\newtheorem{prop}[thm]{Proposition}
\newtheorem{lem}[thm]{Lemma}
\newtheorem{cor}[thm]{Corollary}

\theoremstyle{definition}
\newtheorem{Def}[thm]{Definition}
\newtheorem{ex}[thm]{Example}
\newtheorem{rmk}[thm]{Remark}
\newtheorem{outtheorem}{Theorem}

\newcommand{\bR}{\mathbb{R}}      

\DeclareMathOperator{\Lie}{Lie}  
\DeclareMathOperator{\ad}{ad}   
\DeclareMathOperator{\Ad}{Ad}
\DeclareMathOperator{\Der}{Der}     
\DeclareMathOperator{\GL}{GL}   
\DeclareMathOperator{\SO}{SO}    

\DeclareMathOperator{\Id}{Id}     
\DeclareMathOperator{\Ric}{Ric}     
\DeclareMathOperator{\Span}{span}

\DeclareMathOperator{\tr}{tr}       
\DeclareMathOperator{\rank}{rank}       
 
\DeclareMathOperator{\End}{End}     
\DeclareMathOperator{\mapM}{M}  
\DeclareMathOperator{\mapB}{B}  
\DeclareMathOperator{\mH}{H}  
\DeclareMathOperator{\mS}{S}  

\makeatletter
\DeclareRobustCommand*{\mfaktor}[3][]
{
   { \mathpalette{\mfaktor@impl@}{{#1}{#2}{#3}} }
}
\newcommand*{\mfaktor@impl@}[2]{\mfaktor@impl#1#2}
\newcommand*{\titlemfaktor@impl}[4]{
   \settoheight{\faktor@zaehlerhoehe}{\ensuremath{#1#2{#3}}}%
   \settoheight{\faktor@nennerhoehe}{\ensuremath{#1#2{#4}}}%
      \raisebox{-0.5\faktor@zaehlerhoehe}{\ensuremath{#1#2{#3}}}%
      \mkern-4mu\diagdown\mkern-5mu%
      \raisebox{0.5\faktor@nennerhoehe}{\ensuremath{#1#2{#4}}}%
}
\makeatother

\newtheorem*{thm*}{Theorem}
\newtheorem*{thmA*}{Theorem A}
\newtheorem*{thmB*}{Theorem B}
\newtheorem*{thmC*}{Theorem C}
\newtheorem*{alg*}{Algorithm}
\newtheorem*{lemma*}{Lemma}

\theoremstyle{definition}

\theoremstyle{remark}
\newtheorem*{rmk*}{Remark}
\newtheorem*{notation*}{Notation}

\theoremstyle{definition}

\numberwithin{equation}{section}

\newcommand{\cL}{\mathcal{L}}

\newcommand{\fs}{\mathfrak{s}}
\newcommand{\fh}{\mathfrak{h}}
\newcommand{\fg}{\mathfrak{g}}
\newcommand{\fn}{\mathfrak{n}}
\newcommand{\fz}{\mathfrak{z}}
\newcommand{\fa}{\mathfrak{a}}

\newcommand{\abs}[1]{\left\lvert#1\right\rvert}
\newcommand{\norm}[1]{\left\lVert#1\right\rVert}

\date{}

\begin{document}
\begin{abstract}
We study left-invariant $m$-quasi-Einstein metrics $(S,g,X)$ on solvmanifolds for which the vector field $X$ is left-invariant. For a non-flat unimodular solvmanifold of this type, with Lie algebra $\mathfrak{s}$ and nilradical $\mathfrak{n}$, we prove that $\dim \mathfrak{z}(\mathfrak{n}) \leq \operatorname{rank} \mathfrak{s} + 1$, 
and that equality implies a rigid structure on $\fs$. 
As applications, we classify unimodular solvmanifolds with such metrics which are almost-abelian or of dimension at most five. In the non-unimodular case, we present a structural result for the rank-one extensions of a nilpotent Lie algebra by a normal derivation.
\end{abstract}
\maketitle

\section{Introduction}
We say that a Riemannian manifold $(M,g)$ is an $m$-quasi-Einstein manifold if there is a constant $\lambda \in \mathbb{R}$ and a vector field $X \in \mathfrak{X}(M)$ such that
\begin{equation}\label{main equation}
  \Ric =\lambda g-\frac{1}{2}\mathcal{L}_X g+\frac{1}{m}X^\flat\otimes X^\flat ,     
\end{equation}
where $m$ is a non-zero constant, $\mathcal{L}_X $ is the Lie derivative, and $X^\flat$ is the dual 1-form to $X$ associated with the metric $g$.

The $m$-quasi-Einstein equation above has many interpretations which are important both in geometry and physics. For example, if $X=\nabla\phi$ for a given smooth function $\phi$, we say that $(M^n,g)$ is a gradient $m$-quasi-Einstein manifold, and if $m>1$, equation \eqref{main equation} is equivalent to the Einstein equation for a $(n + m)$-dimensional warped product with base $M^n$. When $m=2$, the solutions to equation \eqref{main equation} are called near-horizon geometries, which are relevant in black hole theory \cite{Kunduri2013-lj}. Moreover, note that the $m$-quasi-Einstein equation reduces to the Einstein equation when $X=0$ and to a Ricci soliton equation when $m=\infty$.

 A simply connected solvable Lie group with a left-invariant metric is called a \textit{solvmanifold}. Einstein and Ricci soliton metrics on solvmanifolds have been extensively studied, with strong structural results obtained by Heber, Lauret, Böhm and Lafuente, among others (see e.g. Jablonski's survey \cite{Jablonski2023} and the references thereof). In this work, we are interested in solutions to equation \eqref{main equation} on solvmanifolds for which $X$ is also left-invariant.

 \begin{Def}
Let $G$ be a Lie group with a left-invariant metric $g$. We say that $g$ is a \textit{totally left-invariant} $m$-quasi-Einstein metric if there is a left-invariant vector field $X$ such that $(G,g,X)$ solves the $m$-quasi-Einstein equation.
\end{Def}

 In~\cite{chen-Liang-Zhu}, Chen–Liang–Zhu showed that on compact Lie groups, any left-invariant $m$-quasi-Einstein metric is necessarily totally left-invariant.
 Gradient totally left-invariant $m$-quasi-Einstein metrics on non-compact homogeneous spaces have been thoroughly studied by Petersen-Wylie \cite{PETERSEN2022101929} and Lafuente \cite{https://doi.org/10.1112/blms/bdu103}. 
 However, in the non-compact case, it is unknown whether all left-invariant $m$-quasi-Einstein metric is totally left-invariant, even for the case of nilmanifolds.
 
 In low dimensions, Lim \cite{Lim2020locally} classified compact locally homogeneous $m$-quasi-Einstein 3-manifolds. In particular, she proved that the $3$-dimensional Heisenberg Lie group $H_3$ is the only non-flat solvmanifold in $3$ dimensions to admit a non-Einstein, totally left-invariant $m$-quasi-Einstein metric $(H_3, g, X).$
Later, \cite{Val26} studied the higher-dimensional case, and showed that in any dimension the Heisenberg nilsoliton is the unique non-flat totally left-invariant $m$-quasi-Einstein metric on a nilmanifold. Notice that this coincides with the classification of left-invariant Sasakian nilmanifolds, indeed, the Heisenberg nilsoliton metric is Sasakian $\alpha$-Einstein (see \cite{AndradaFinoVezzoni2009}).
Moreover, in \cite{Val26} it was shown that on a non-flat unimodular solvmanifold with a totally left-invariant $m$-quasi-Einstein metric, the left-invariant vector field $X$ spans the center $\fz(\fs)$ of $\fs\coloneqq\text{Lie}(S)$.

 In this paper, we first obtain algebraic structural properties of unimodular solvable Lie groups admitting totally left-invariant $m$-quasi-Einstein metrics, building on the results in \cite{Val26}. Consider a solvable Lie algebra $\fs$ with nilradical $\fn.$ Then we define rank $\fs = \dim(\fs)-\dim(\fn).$ Our first main result is the following inequality and rigidity result.

\begin{outtheorem}\label{thm:A}
     Let $(S,g)$ be a non-flat unimodular totally left-invariant $m$-quasi-Einstein solvmanifold with Lie algebra $\fs$, nilradical $\fn,$ and where $\fz(\n)$ denotes the center of $\fn.$ Then $\dim\fz(\n) \leq \rank \fs+1$, with equality implying that $\fn^\perp$ is an abelian Lie subalgebra and that $\fn$ is a direct product of a Heisenberg Lie algebra and an abelian Lie algebra.
\end{outtheorem}

As applications of this theorem, we show that every unimodular almost-abelian \tliqE\ solvmanifold is either flat or the three-dimensional Heisenberg. With these structural properties at hand, we can then classify unimodular \tliqE\ solvmanifolds up to dimension 5.

\begin{outtheorem}\label{thm:B}
    The only non-flat unimodular \tliqE\ solvmanifolds up to dimension 5 are the three- and five-dimensional Heisenberg Lie groups with the nilsoliton metric and $Sol_1^4$, up to isometry.
\end{outtheorem}

Here, $Sol_1^4$ is one of the maximal model geometries in dimension 4 (see e.g. \cite[Table 1]{WALL1986119}).

A particular case of interest is the unimodular rank-one case. In this setting, we show that  $\dim\fz(\fn)\leq 2$, and with equality, there is a unique unimodular \tliqE\ solvmanifold which is isometric to the Heisenberg nilsoliton. We, furthermore, show that the only \tliqE\ unimodular rank-one extension of Heisenberg is by a normal derivation (see the construction in \cite{Val26}). It remains open whether there are unimodular \tliqE\ solvmanifolds non-isometric to normal extensions of Heisenberg.

In the non-unimodular rank-one extension case, we have a result that could help the classification in the future. 
\begin{outtheorem}\label{thm:C}
Let $(S,g,X)$ be a rank-one totally left-invariant $m$-quasi-Einstein solvmanifold with Lie algebra $\fs=\bR\xi\ltimes_D\fn$, where $\xi\perp\fn$ is a unit vector and $D=\ad_\xi|_{\fn}$ is normal. Let $X=\alpha\xi+y$ with $\alpha\in\bR$ and $y\in\fn$. Then $y$ lies in the center of $\fn$ and satisfies $Dy=\frac{2\alpha}{m}\,y$. Moreover:
\begin{enumerate}
\item If $\alpha=0$, then $X$ lies in the center of $\fs$; in particular, $X$ is Killing.
\item If $\alpha\neq0$ and $y=0$, then $X$ is a gradient field and $(\fn,g|_{\fn\times\fn})$ is a nilsoliton.
\item If $\alpha\neq0$ and $y\neq0$, then $X$ is neither Killing nor a gradient field.
\end{enumerate}
\end{outtheorem}
In case (2), once $X$ is known to be a gradient field, the nilsoliton property also follows from \cite{PETERSEN2022101929}.\\

The paper is organized as follows. In Section \ref{section:prelim}, we establish some of the preliminaries on Riemannian Lie groups we will need. In Section \ref{section:unimodular}, we prove Theorem \ref{thm:A} and the structural results regarding the unimodular rank-one case.  In Section \ref{section:low dimensions}, we classify unimodular \tliqE\ solvmanifolds up to dimension $5$. Finally, in Section \ref{section:non-unimodular}, we prove structural results for the non-unimodular rank-one case.\\

\textit{Acknowledgements.}  The first-named author thanks Daniel Rotmeister for discussions about isometric one-dimensional extensions of metric Lie algebras that led to Lemma \ref{lemma:isometric equiv}.\\

\textit{AI Declaration:} 
The authors used AI tools only for literature review and to improve readability. It did not generate theorem statements, proofs, examples, computations, or references. All mathematical claims and citations were independently verified by the authors.

\section{Preliminaries}\label{section:prelim}
Let $(S,g)$ be a solvmanifold. Using the left action, we will identify any left-invariant tensor on a Lie group $G$ with the corresponding multilinear form at the origin. In particular, we will identify a left-invariant metric with an inner product $g$ on $\fs \coloneqq \Lie(S)$, and do the same for the \textit{Ricci tensor} $\Ric_g$.

With this correspondence we may identify once and for all the geometry of a simply connected solvmanifold with a metric solvable Lie algebra $(\fs,g)$. 

From \cite[Equation (25)]{lauret2010riccisolitonsolvmanifolds}, the Ricci tensor $\Ric_g$ of the solvmanifold $(\mathfrak{s}, g)$ decomposed as $\fs = \fa\overset{\perp}{\oplus}\fn$, where $\fn$ is the nilradical of $\fs$, is given by 

\begin{align}\label{eq1:uniRicci}
    \Ric_g(\xi,\xi) =& -\Vert \mS(D_\xi)\Vert^2 -\frac{1}{2}\sum_i\Vert[\xi,\xi_i] \Vert^2-g\left(\mS(\ad_{\mH})\xi,\xi)\right) \\ \label{eq2:uniRicci}
    \Ric_g(x,\xi) =& -\frac{1}{2}g( \ad \xi,\ad x )-g\left(\mS(\ad_{\mH})\xi,x\right)\\ \label{eq3:uniRicci}
 \Ric_g(x,x) =& \Ric^{\fn}(x,x) + \frac{1}{2}\sum_i g\left(\left[D_i,D^t_i\right]x,x\right) +\frac{1}{4}\sum_{i,j} g\left([\xi_i,\xi_j],x\right)^2 \\ 
 &-g\left(\mS(\ad_{\mH})x,x\right) \nonumber
\end{align}
where $x\in\fn$, $\xi\in\fa$, $\{ \xi_i \}$ is an orthonormal basis of $\mathfrak{a}$, $D_i$ is the the orthogonal projection  to $\fn$ of $\ad \xi_i \vert_\mathfrak{n}$ for all $i \in \{1, \dots, \dim \mathfrak{a} \}$, and $\mS(\cdot)$ is the symmetrization of a linear map. Moreover, $\Ric^\fn$ is the Ricci tensor of $(\fn,\left.g\right\vert_{\fn\times \fn})$ and $\mH$ is the mean curvature vector defined by $g(H,Y)\coloneqq \tr \ad_{Y}$, for all $Y \in \fs$. Note that $\mH=0$ if, and only if, $\fs$ is unimodular.

In the rank-one case, i.e. $\dim \fa =1$, we denote our solvmanifold as the semidirect product $\fs =\bR\xi \ltimes\fn,$ where $\ad_\xi=D \in \Der(\fn),$ or also as $\fs =\bR\xi \ltimes_{D}\fn.$ 

Moreover, we say $(\fs,g)$ is a one-dimensional extension of $(\fn,h)$, if $\fs=\bR\xi \ltimes_{D}\fn$ and $g$ is defined as $g(\xi,\xi)=1, g(\xi,\fn)=0,$ and $g|_{\fn\times \fn}=h.$

\begin{rmk}
   Note that the Ricci tensor $\Ric_g^\mu$ on $\fg$ is determined by the pair $(\mu,g)$ consisting of the Lie brackets $\mu$ of $\fg$ and the inner product $g$. In the general case, $\Ric = \Ric_g^\mu$ can be decomposed as the following terms \cite[Equation (21)]{lauret2010riccisolitonsolvmanifolds}
    \begin{equation}\label{eq:GIT Ricci formula}
        \Ric = \mapM - \frac{1}{2} \mapB -\mS(\ad_H)
    \end{equation}
    where $\mapB$ is the endomorphism induced by the Cartan-Killing endomorphism, $\mH$ is the mean-curvature vector defined as $g(\mH, X)\coloneqq\tr\ad_X$, and $\mapM$ is proportional to the  moment map of a reductive action of $\GL(\fg)$ on $\mu$, and which is defined by 
    \begin{equation}\label{eq:momentummap}
              \tr \mapM E = \frac{1}{4} g( \pi(E) \mu, \mu ),
    \end{equation} 
    for all $E \in \End(\mathfrak{g})$, where 
    \begin{equation}\label{eq:pi action}
        \pi(E)\mu \coloneqq E\mu(\cdot,\cdot)-\mu(E\cdot,\cdot)-\mu(\cdot,E\cdot)
    \end{equation}
\end{rmk}

\section{Unimodular \tliqE\ solvmanifolds} \label{section:unimodular}

The main result of this section is the following structural result for unimodular \tliqE\ solvmanifolds.

First, recall that by \cite[Theorem 4.6]{Val26} a non-flat unimodular \tliqE\ solvmanifold ($\fs,g,X)$ has that $X$ spans the center $\fz(\fs)$, $\lambda<0$, and $m >0$. Thus, equation \eqref{main equation} becomes
\begin{equation}\label{eq:unimod QE}
    \Ric_g = \lambda \Id + cZ\otimes Z^\flat, 
\end{equation}
    where $c\geq0$, $\lambda<0$, $Z^\flat\coloneqq g(Z,\cdot)$, and $Z$ is a unit vector field spanning $\fz(\fs)$. 

    \begin{thm}\label{thm:dimensionbound}
        Let $(\fs,g)$ be a non-flat unimodular \tliqE\ solvmanifold. Then $\dim\fz(\n) \leq \rank \fs+1$. Moreover, if $\dim\fz(\n)-1=\rank(\fs)=k$, then $\fa = \fn^\perp$ is an abelian Lie subalgebra with $D_\xi \coloneqq\left.\ad_{\xi}\right\vert_\fn$, $\xi\in\fa$, given by
            \[
D_\xi =
\begin{pmatrix}
\fz(\fn) & \mathcal{V} \\[2pt]
\noalign{\vskip 2pt}
\hline
\noalign{\vskip 2pt}
\bar{D} & 0 \\
0 & K
\end{pmatrix}, \hspace{0.2cm}\text{where}
\hspace{0.5cm}
	\bar{D}=\begin{pmatrix}
\fz(\fs) & \mathbb{R}^k \\[2pt]
\noalign{\vskip 2pt}
\hline
\noalign{\vskip 2pt}
0 & e \\
0 & C
\end{pmatrix},
\]
$C,K$ are skew-symmetric, and $\fn= \mathbb{R}^{k}\times \h_{2n+1}$, where $\fh_{2n+1}$ is the $(2n+1)$-dimensional Heisenberg Lie algebra.
    \end{thm}
        \begin{proof}
    Consider the $m$-quasi-Einstein condition \eqref{eq:unimod QE} with the unit left-invariant vector field $Z$ such that $\fz(\fs)=\bR Z$.
    
    Let us consider the orthogonal decomposition $\mathfrak{s} = \fa\overset{\perp}{\oplus}\fn$. Note that, in the unimodular case, for $x\in \fn$, equation \eqref{eq3:uniRicci} reads
    \begin{equation}\label{eq:Ricciforn}
        \Ric(x, x) = \Ric^\fn(x, x) + \frac{1}{2}\sum_k g( [D_k, D_k^t]x, x ) +\frac{1}{4}\sum_{k,j} g\left([\xi_k,\xi_j],x\right)^2,
    \end{equation}
    where $\{ \xi_i \}$ is an orthonormal basis for $\mathfrak{a}$ and $D_i$ is the the orthogonal projection  to $\fn$ of $\ad \xi_i \vert_\mathfrak{n}$ for all $k \in \{1, \dots, d\coloneqq\dim \mathfrak{a} \}$.
    
    The center $\fz(\fn)$ of the nilradical is a characteristic ideal, so it is preserved by any derivation $D \in \Der(\fn)$. For each $\xi_k$, $k=1,\ldots,d$, let us consider $\bar{D}_k \coloneqq \left.D_k\right\vert_{\fz(\fn)}$.

   Let us take $\mathcal{E} \coloneqq Z^\perp \subset  \fz(\fn)$ and take an orthonormal basis for $\fn$ adapted to such decomposition $\fn = \mathbb{R}Z\overset{\perp}{\oplus} \mathcal{E} \overset{\perp}{\oplus} \mathcal{V}$. Then
	\[
	D_k = \begin{pmatrix} 
    	\bR Z &\mathcal{E} & \mathcal{V} \\
		\hline 
        0 & e_k & b_k    \\
		0&C_{k} & A_k \\ 
		0 &0 & X_k 
	\end{pmatrix},
	\]
    and computing the commutator of $D_k$ and its adjoint $D_k^t$ we get that
    \begin{align*}
        &[D_k,D_k^t] =\\
        &\begin{pmatrix} 
     \bR Z &\mathcal{E} & \mathcal{V}\\
		\hline 
		e_ke^t_k+b_kb_k^t&\ldots&\ldots\\ 
        \vdots &[C_k,C_k^t]+  A_kA_k^t -e_k^te_k\\ 
		\vdots && [X_k,X_k^t] -  A^t_kA_k-b_k^tb_k
	\end{pmatrix}.
    \end{align*}
    Let $\{u_j\}$ be an orthonormal basis for $\mathcal{E}$, then we have that
    \begin{align}\label{RA1}
        \sum_{j}g\left([D_k, D_k^t]u_j,u_j\right) =& \ \sum_{j}g\left(A_kA_k^tu_j,u_j\right) -\sum_{j}g(e_k^te_k(u_j),u_j)\nonumber\\
        =& \ \tr A_kA_k^t -\tr e_k^te_k.
    \end{align}

    Note also that for $u \in \fz(\fn)$, $\Ric^\fn(u,u)\geq0$. 

    On the other hand, using that 
    \begin{align*}
        \Ric(\xi_k,\xi_k)\leq & -\tr (\mS(D_{k})^2) \\ 
        =&-\frac{1}{2}\tr \left(e_k^te_k + b_k^tb_k+A_kA_k^t\right)
        -\tr(\mS(C_k)^{2})-\tr(\mS(X_k)^{2}).
    \end{align*}
    Recall that if $x \in \fz(\fn)$, then $\Ric^\fn(x,x) \geq0$. So, from the quasi-Einstein condition, $\Ric(\xi,\xi) = \Ric(u,u)$, for unit vectors $u\in \mathcal{E}$ and $\xi \in \fa$, we conclude that 
    \begin{align*}
    - \frac{1}{2\dim \fa}\sum_{k=1}^{\dim \fa}\tr e_k^te_k \geq&  \ \frac{1}{\dim\fa}\sum_{k=1}^{\dim \fa}\Ric(\xi_k,\xi_k) \\
      =& \ \frac{1}{\dim \mathcal{E}}\sum_{j=1}^{\dim E}\Ric(u_j,u_j)\\
      \geq& -\frac{1}{2 \dim \mathcal{E}}\sum_{k=1}^{\dim \fa}\tr e_k^te_k,
    \end{align*}
   where the last inequality follows from \eqref{RA1}. This implies that either $\sum_{k=1}^{\dim \fa}\tr e_k^te_k=0$ or $\dim \mathcal{E} \leq \dim \fa$, i.e., $\dim \fz(\fn) \leq \dim \fa +1$. In the first case, we have moreover that  $\mS(X_k)=\mS(C_k)=A_k=b_k=0$, for all $k = 1, \ldots, \dim \fa$ and, by the Ricci formula \eqref{eq1:uniRicci}, that $\sum_{j,k}\Vert[\xi_j,\xi_k] \Vert^2 =0$. This means that $\ad_{\xi_k}$ are commuting skew-symmetric maps and thus we must have a flat metric by \cite[Theorem 5.1]{MILNOR1976293}, which is a contradiction.
    
    Furthermore, equality in the second case implies that $\mS(X_k)=\mS(C_k)=A_k=b_k=0$, for all $k = 1, \ldots, \dim \fa$ and, by the Ricci tensor formula \eqref{eq:Ricciforn} on the direction of $\mathcal{E} \subset \fz(\fn)$, we have that $\sum_{j,k}\Vert[\xi_j,\xi_k] \Vert^2 =0$ and $\mathcal{E} \perp [\fn,\fn]$.

    Finally, consider the Lie algebra $\fn'\coloneqq \mathbb{R} Z \oplus \mathcal{V}$. Note that 
  \begin{align*}
       \Ric^{\fn'} = \left.\Ric^{\fn}\right\vert_{\fn'} = \lambda \Id + (c-\frac{1}{2}\sum_ke_ke^t_k)Z\otimes Z^\flat,
    \end{align*}
 which means that $\fn'$ is a non-flat \tliqE\ nilmanifold. By  \cite[Theorem 3.12]{Val26}, it must be isomorphic to the Heisenberg Lie algebra.
    \end{proof}

\begin{ex}\label{ex:unique example of case 2}
		Consider the following derivation $D$ acting on $\fn \coloneqq \bR \times \fh_3 $, where $\fh_3$ is the $3$-dimensional Heisenberg Lie algebra with $[x,y]=cz$ and $\{z,w,x,y\}$ an orthonormal basis such that
		\[
		D = \begin{pmatrix}
			\mathbb{R}z & \mathbb{R}w & \mathbb{R}x & \mathbb{R}y \\
			\hline
			0 & c & 0 & 0 \\
			0 & 0 & 0 & 0 \\
			0 & 0 & 0 & -1 \\
			0 & 0 & 1 & 0
		\end{pmatrix}.
		\]
		It is easy to see that the one-dimensional extension $\fs = \mathbb{R}\xi\ltimes_D\fn$ is a totally left-invariant $m$-quasi-Einstein metric on with $\dim\fz(\fn)=2$. This example easily generalizes to any $\fs = \mathbb{R}\xi \ltimes_D (\mathbb{R}\times\fh_{2n+1})$, where $\h_{2n+1}$ is the Heisenberg Lie algebra with its totally left-invariant  $m$-quasi-Einstein metric, with orthonormal basis $\{x_i,y_i,z\}$, such that $[x_i,y_i]=cz$, $i=1,\ldots,n$, and $Dx_i=y_i$, $Dy_i=-x_i$, $Dw=cz$.
	\end{ex}

    Indeed, the example above is the only possibility for when $\dim \fz(\fn)=2=\rank \fs+1$.

\begin{cor}\label{prop:case2 is unique}
Let $(\fs = \mathbb{R}\xi \ltimes_D \fn, g)$ be a non-flat rank-one unimodular \tliqE\ solvmanifold. If $\fn$ has a $2$-dimensional center, then we have that $\fs = \mathbb{R}\xi \ltimes_D (\mathbb{R}\times\fh_{2n+1})$ as in Example \ref{ex:unique example of case 2}.

\end{cor}
\begin{proof}
From the equality case of Theorem \ref{thm:dimensionbound}, we have that $\fs =\mathbb{R}\xi\overset{\perp}{\oplus}\mathbb{R}z\overset{\perp}{\oplus}\mathbb{R}w\overset{\perp}{\oplus}\mathcal{V}$, with $\mathbb{R}z\overset{\perp}{\oplus}\mathcal{V} = \fh_{2n+1}$ with its unique (up to scaling and isometry) totally left-invariant $m$-quasi-Einstein metric. Furthermore, 

\[
D \coloneqq\left.\ad_{\xi}\right\vert_\fn =
\begin{pmatrix}

\noalign{\vskip 2pt}
\mathbb{R}z & \mathbb{R}w & \mathcal{V} \\[1pt]
\noalign{\vskip 2pt}
\hline
\noalign{\vskip 2pt}
0 & e & 0 \\
0 & 0 & 0 \\
0 & 0 & K
\end{pmatrix},
\]
where $K$ is skew-symmetric.

\end{proof}

    Note that the solvmanifold above is isometric to the unique totally left-invariant $m$-quasi-Einstein-metrict on Heisenberg, which is the Heisenberg nilsoliton. Indeed, this follows from the following lemma, which is presumably well known, but we add here a proof for the sake of completeness.

 \begin{lem}\label{lemma:isometric equiv}
        Let $(\fg_D = \mathbb{R}\xi\ltimes_D\fg',g)$ be a one-dimensional extension of $(\fg',g)$ by $D_1=K+D_2$, where $D_2 \in \text{Der}(\fg')$, $K \in \mathfrak{so}(\fg',g)$, and $[D_1,D_2]=0$. Then the Riemannian Lie group induced by $(\fg_{D_1},g)$ and $(\fg_{D_2},g)$ are isometric.
  \end{lem}
  \begin{proof}
      Consider the simply connected integral groups $G_{D_1}$ and $G_{D_2}$ respectively of $\fg_{D_1}$ and $\fg_{D_2}$. Note that they are diffeomorphic to $M\coloneqq \mathbb{R}\times G'$, where $G'$ is the integral simply connected group of $\fg'$. Consider the corresponding left-invariant metrics, $g^{D_1}$ and $g^{D_2}$, defined by the inner product $\left.g\right\vert_{\fg'\times\fg'}$, $\Vert \xi\Vert=1$, and $g(\xi,\fg')=0$. Let $(s,x)\in M$ and consider an arbitrary vector field $V(s,x) = \frac{d}{dt}\left.(s,(\exp tv)\cdot x)\right\vert_{t=0}+a\frac{d}{ds}$, where $v \in \fg'$ and $a \in \mathbb{R}$. Then,
      \begin{align*}
          g^{D_1}_{(s,x)}\left(V(s,x),V(s,x)\right)&= g\left({L^{D_1}_{(s,x)^{-1}}}_*V(s,x),{L^{D_1}_{(s,x)^{-1}}}_*V(s,x)\right)\\
          &=g\left(\phi^{D_1}_{-s}\circ \Ad_x(v) +a\frac{d}{ds},\phi^{D_1}_{-s}\circ \Ad_x(v) +a\frac{d}{ds}\right)\\
          &=g\left(\phi^{K}_{-s}\circ\phi^{D_2}_{-s}\circ \Ad_x(v) +a\frac{d}{ds},\phi^{K}_{-s}\circ\phi^{D_2}_{-s}\circ \Ad_x(v) +a\frac{d}{ds}\right)\\
          &=g\left(\phi^{D_2}_{-s}\circ \Ad_x(v) +a\frac{d}{ds},\phi^{D_2}_{-s}\circ \Ad_x(v) +a\frac{d}{ds}\right)\\
          &=g^{D_2}_{(s,x)}\left(V(s,x),V(s,x)\right)
      \end{align*}
      where we used that $(s,x)_i^{-1}=(-s,\Phi^{D_i}_{-s}(x^{-1}))$ and $\phi^{D_i}$ is the Lie algebra automorphism induced by the Lie group automorphism $\Phi^{D_i}$, for $i=1,2$. In the third equality, we used that $[D_2, K]=0$, and in the second-to-last equality, that $\phi^{K} \in \SO(\fg',g)$.
  \end{proof}

  \begin{rmk}\label{rmk:isometric equiv for standard}
 
     Note that an extension $\fs = \fa\ltimes\fg'$ of $\fg'$ by an abelian Lie algebra $\fa$ can be realized as finitely many one-dimensional extensions. Thus, Lemma \ref{lemma:isometric equiv} is also true in this case.
     In particular, this means that the metric in Theorem \ref{thm:dimensionbound} does not depend on the skew-symmetric part $K$.
  \end{rmk}

  \begin{rmk}
      Lemma \ref{lemma:isometric equiv} is a generalization of the well-known fact that a solvmanifold $(\fs=\fa\ltimes_D\fn,g)$ for which $\fa$ is an abelian Lie algebra acting on $\fn$ via normal derivations is isometric, via the identity map, to the solvmanifold $(\fs\ltimes_{\mS(D)}\fn,g)$, where you replace $D_\xi$ with $\mS(D_\xi)$, for all $\xi \in \fa$ \cite[Proposition 2.5]{Heber98}. Indeed, if $D \in \Der(\fn)$ is normal, then its symmetric and skew-symmetric parts are commuting derivations. 
  \end{rmk}
\subsection{Almost abelian and standard solvmanifolds}
    Almost abelian Lie algebras are solvable Lie algebras $\fs$ that have a codimension-one abelian ideal $\mathfrak{v}$. As such, left-invariant metrics on $\fs$ can be denoted as one-dimensional extensions $\fs=\mathbb{R}\ltimes\mathfrak{v}$. The lowest-dimensional non-abelian almost-abelian Lie algebra is the $3$-dimensional Heisenberg Lie algebra $\fh_3.$
    
	\begin{cor}\label{cor:almost abelian is flat}
		Let $(\mathfrak{s}, g)$ be a unimodular almost abelian \tliqE\ solvmanifold. Then it is either flat or $\fh_3$.
	\end{cor}
    \begin{proof}
     By Theorem \ref{thm:dimensionbound}, if $(\fs,g)$ is not flat, then $\dim \fn=\dim\fz(\fn) \leq 2.$ A unimodular solvable Lie algebra of dimension at most two is abelian, so $\fn=\bR^2$ and equality holds in Theorem \ref{thm:dimensionbound}. Then $D=\ad_\xi|_{\fn}$ has the form described there with $C$ a skew-symmetric $1\times1$ block, that is, $C=0$, so $D$ is nilpotent. Hence, $\fs=\bR\ltimes_D\bR^2$ is nilpotent, hence $\fs=\fh_3.$
\end{proof} 

     Recall that a solvmanifold is called \textit{standard} if the orthogonal complement of the nilradical $\fa = \fn^\perp$ is a (necessarily abelian) Lie subalgebra. This is a natural generalization of rank-one solvmanifolds, and many geometric structural results which are true for rank-one solvmanifolds are also true for standard ones (cf. \cite{Heber98}). The following results concern standard \tliqE\ solvmanifolds.

    \begin{prop}\label{prop:heisenberg implies D normal}
		Let $\mathfrak{s} = (\fa \ltimes \fh_m, g)$ be a unimodular standard \tliqE\ solvmanifold, where $\h_m$ is the $m$-dimensional Heisenberg Lie algebra. Then the abelian Lie algebra $ \fa$ is composed of normal derivations of $\fh_m$.
	\end{prop}
    \begin{proof}
		Let $\xi \in \fa \coloneqq \fh_m^\perp$ and $D\coloneqq\left.\ad_\xi\right\vert_{\fh_m}$. Let $Z \in \fz(\fs)$ be the vector field solving the \tliqE\ equation $\eqref{eq:unimod QE}$ and $\mathcal{V} \coloneqq Z^\perp \subset \fh_m$. Let $0\neq x \in \mathcal{V}$ and $\ker_{\ad_x} \perp y \in \fh_m$, thus that $[x, y] = eZ\neq0$ and $\mathcal{V}=\ker_{\ad_x} \overset{\perp}{\oplus}\mathbb{R}y$. 
        Considering the Ricci tensor equation \eqref{eq2:uniRicci} in the unimodular standard case, we have that
		\[
		0=-2\Ric(\xi, x) = g\left(D y, [x, y] \right)= eg(Dy,Z).
		\]
        Now, since the linear map
        \begin{align*}
            \mathcal{V}&\to \mathcal{V}^* \\
            x &\mapsto g([x,\cdot],Z) 
        \end{align*}
        is an isomorphism, we have that for any hyperplane $H$ in $\mathcal{V}$ there is an $x \in \mathcal{V}$, such that $\ker_{\ad_x}=H$. Therefore, for any $y \in \mathcal{V}$, there is an $x \in \mathcal{V}$ such that $y \perp\ker_{\ad_x}$, which in turn implies $g(Dy,Z)=0$, for all $y \in \fh_m$. In other words, $D^tZ=0$. Since $\xi \in \fa$ was arbitrary this holds for all $\xi \in \fa$. Let $\{\xi_i\}_i$, $i=1,\ldots,\dim\fa$ be an orthonormal basis for $\fa$ and $D_i\coloneqq\left.\ad_{\xi_i}\right\vert_{\fh_m}$.

		Taking the trace of $\Ric|_{\fh_m}$ with $\sum_i[D_i, D_i^t]$ we get
		\[
		\tr\left(\Ric|_{\fh_m} \sum_i[D_i, D_i^t]\right) = \lambda \tr\sum_i[D_i, D_i^t] + c g\left(\sum_i[D_i, D_i^t]Z, Z \right) = 0
		\]
		Recalling now equation \eqref{eq3:uniRicci} for $\Ric|_{\fh_m}$, we get $\Ric|_{\fh_m} = \Ric^{\fh_m} + \frac{1}{2}\sum_i[D_i, D_i^t]$. Thus, using formula \eqref{eq:GIT Ricci formula} for $\Ric^{\fh_m}$ we get that
		\begin{align*}
		0=&\tr(\Ric^{\fh_m} \sum_i[D_i, D_i^t]) + \frac{1}{2}\left\Vert \sum_i[D_i, D_i^t]\right\Vert^2 \\
        =& \ \frac{1}{4}\sum_i\Vert \pi(D_i^t) [\cdot,\cdot]_{\fh_m}\Vert^2 + \frac{1}{2}\left\Vert \sum_i[D_i, D_i^t]\right\Vert^2\geq0.
	\end{align*}
		Therefore, $ \sum_i[D_i, D_i^t]=0$, and since $\fa \subset \mathfrak{gl}(\fh_m)$ is an abelian Lie algebra, this implies $D_{\xi}$ is normal for each $\xi \in \fa$.
	\end{proof}
    
    \begin{Def}
        We say a standard solvmanifold $\fs=\fa\ltimes\fn$ is \textit{normal}, or a \textit{normal extension} of $\fn$, if $\fa$ acts on $\fn$ via normal derivations.
    \end{Def}
    \begin{cor}
        Let $\mathfrak{s}$ be a rank-one unimodular solvmanifold which admits a normal \tliqE\ metric $g$. Then $g$ is the unique \tliqE\ metric on $\mathfrak{s}$ up to isometry and scaling. 
    \end{cor}
    \begin{proof}
        This follows from Proposition \ref{prop:heisenberg implies D normal} and the fact that by \cite[Theorem 4.14]{Val26} rank-one normal \tliqE\ unimodular solvmanifolds have a Heisenberg nilradical.
    \end{proof}

\section{Classification of unimodular \tliqE\ solvmanifolds up to dimension 5}\label{section:low dimensions}

Combining Theorem \ref{thm:dimensionbound}, Corollary \ref{cor:almost abelian is flat}, Example \ref{ex:unique example of case 2}, Proposition \ref{prop:heisenberg implies D normal}, and the results in \cite{Val26}, we classify unimodular \tliqE\ solvmanifolds up to dimension 5.

\begin{thm}\label{thm:classification}
    The non-flat unimodular totally left-invariant $ m$-quasi-Einstein solvmanifolds up to dimension 5 are $\fh_3$; the rank-one normal extension $\mathbb{R}\xi\ltimes\fh_3$; and $\fh_5$.
\end{thm}

Indeed, we show that there are algebraic obstructions to the existence of \tliqE\ metrics on the missing solvmanifolds. Note that up to dimension 4 the only irreducible nilpotent Lie algebras are the 3-dimensional Heisenberg Lie algebra $\fh_3$ and the  4-dimensional filiform one $\mathfrak{f}_4$ (see e.g. \cite{SkjelbredSund1978}).

\begin{proof}
   For almost-abelian solvmanifolds, and thus for dimensions smaller than or equal to 3,  by Corollary \ref{cor:almost abelian is flat} the only candidates are flat or $\fh_3$. In dimension 4 with $\rank(\fs)=1$, we have, by \cite[Table1]{Val26}, the normal one-dimensional extension $\mathbb{R}\xi\ltimes\fh_3$, which is the maximal model geometry $Sol^4_1$. In dimension 5, we have Example \ref{ex:unique example of case 2} which is isometric to $\fh_5$. We must now discard the other unimodular solvable Lie algebra candidates. None of the following remaining candidates admit a \tliqE\ metric.

\begin{enumerate}
    \item \textbf{Dimension 4:} $\rank(\fs)=2$ with nilradical $\fn=\mathbb{R}^2$. 

    The condition implies that there are two linearly independent vectors $A,B \notin\fn$ such that their adjoint action restricted to $\fn$ belongs to $\mathfrak{sl}(2,\mathbb{R})$ and commutes. Since $\mathfrak{sl}(2,\mathbb{R})$ has a dimension 1 maximal abelian Lie algebra, this means that these induced maps are linearly dependent. This, in turn, implies that there is a linear combination $\tilde{A} =aA+bB$ that acts trivially on $\fn$, hence $\mathbb{R}\tilde{A}\oplus\fn$ is an abelian ideal of $\fs$. This contradicts the maximality of the nilradical.
 
   \item \textbf{Dimension 5:} $\rank(\fs)\geq 3$. 
   Same reason as the previous case in dimension 4. 
    
    \item \textbf{Dimesion 5:} $\rank(\fs)=2$ with nilradical $\fn=\mathbb{R}^3$.  
Since $\dim\fz(\fn)=3=\rank(\fs)+1$, we are in the equality case of Theorem \ref{thm:dimensionbound}. Hence $\fa=\fn^\perp$ is an abelian Lie subalgebra and, if $\{Z,x,y\}$ is an orthonormal basis of $\fn=\mathbb{R}^3$ with $\mathbb{R}Z=\fz(\fs)$ and $\{\xi_1,\xi_2\}$ is an orthonormal basis of $\fa$, then the derivations $D_k\coloneqq\left.\ad_{\xi_k}\right\vert_{\fn}$, $k=1,2$, are
    \[
D_k=
\begin{pmatrix}
Z & x & y\\
\hline
0 & a_k & b_k\\
0 & 0 & c_k\\
0 & -c_k & 0
\end{pmatrix},
\]
    for some $a_k,b_k,c_k\in\mathbb{R}$. Since $(c_1,c_2)\in\mathbb{R}^2$, there is $(t_1,t_2)\neq(0,0)$ such that $t_1c_1+t_2c_2=0$. Let $\xi\coloneqq t_1\xi_1+t_2\xi_2\neq0$. Then
    \[
\left.\ad_{\xi}\right\vert_{\fn}=t_1D_1+t_2D_2=
\begin{pmatrix}
Z & x & y\\
\hline
0 & t_1a_1+t_2a_2 & t_1b_1+t_2b_2\\
0 & 0 & 0\\
0 & 0 & 0
\end{pmatrix},
\]
    which squares to zero. Thus, $\mathbb{R}\xi\oplus\fn$ is a nilpotent ideal of $\fs$, contradicting the maximality of the nilradical.

     \item \textbf{Dimesion 5:} $\rank(\fs)=2$ with nilradical $\fn=\fh_3$.
      The argument is the same as in the case of $\rank(\fs)=2$ with nilradical $\fn=\mathbb{R}^2$.  
       Let $D\coloneqq\left.\ad_\xi\right\vert_{fn}$, $\xi\in \fa$, then
\[
D=
\begin{pmatrix}
Z & x & y\\
0 & a & b\\
0 & \multicolumn{2}{c}{\raisebox{-0.8em}{$C$}}\\
0 & & 
\end{pmatrix},
\]
where $C \in \mathfrak{sl}(2,\mathbb{R})$. Let $\xi_1,\xi_2 \in \mathfrak{s}$ be linearly independent elements perpendicular to $\fh_3$, then the fact that $[\xi_1,\xi_2] \in \fh_3$ implies that the $C_i$ blocks of $\ad_{\xi_i}$ commute. Thus, there is $0\neq\xi \perp\fh_3$ such that $C=0$, which means that $\xi\oplus\fh_3$ is a nilpotent ideal, which contradicts $\rank(\fs)=2$.
    
\item \textbf{Dimesion 5:} $\rank(\fs)=1$ with nilradical $\mathfrak{f}_4$.
Suppose, on the contrary, that $(\fs,g)$ is such a solvmanifold, with $\mathfrak{s}= \mathbb{R}\xi \ltimes \mathfrak{f}_4$, where $\mathfrak{f}_4$ is the four-dimensional filiform Lie algebra. Recall that $\fz(\mathfrak{f}_4)$ is one-dimensional, $[\mathfrak{f}_4,\mathfrak{f}_4]$ is two-dimensional, and the centralizer of $[\mathfrak{f}_4,\mathfrak{f}_4]$ in $\mathfrak{f}_4$ is three-dimensional. Taking unit vectors adapted to the flag
    \[
\fz(\mathfrak{f}_4)\subset[\mathfrak{f}_4,\mathfrak{f}_4]\subset\{v\in\mathfrak{f}_4 : [v,[\mathfrak{f}_4,\mathfrak{f}_4]]=0\}\subset\mathfrak{f}_4,
    \]
    we obtain an orthonormal basis $\{Z,y,w,x\}$ of $\mathfrak{f}_4$ whose only non-zero brackets are
\begin{equation*}
[x, y] = \gamma Z, \quad [x, w] = \alpha y + \beta Z,
\end{equation*}
with $\gamma\neq0$ and $\alpha\neq0$. Since $\fz(\fs)$ is one-dimensional and contained in $\fz(\mathfrak{f}_4)$, we have $\mathbb{R}Z = \fz(\fs)$.
Let $D \coloneqq \left.\ad_\xi\right\vert_{\mathfrak{f}_4}$. Then $DZ=0$, since $Z\in\fz(\fs)$. Moreover, $D$ preserves the derived algebra $[\mathfrak{f}_4,\mathfrak{f}_4]=\Span(Z,y)$, and also its centralizer $\Span(Z,y,w)$: indeed, if $[v,u]=0$ for all $u\in[\mathfrak{f}_4,\mathfrak{f}_4]$, then
\[
[Dv,u]=D[v,u]-[v,Du]=0,
\]
because $Du\in[\mathfrak{f}_4,\mathfrak{f}_4]$. Hence
\begin{equation*}
D = \begin{pmatrix}
Z & y & w & x\\
\hline
0 & a & c & g \\
0 & b & d & h \\
0 & 0 & e & i \\
0 & 0 & 0 & j
\end{pmatrix},
\end{equation*}
Then we have that
\begin{align*}
0=\gamma DZ=D[x, y] &= [Dx, y] + [x, Dy] \\
&= j[x, y] + b[x,y]= (j+b)\gamma Z.
\end{align*}
Thus, $j=-b$. Also,
\begin{align*}
\alpha \left( aZ + b y \right)&=\alpha Dy+\beta DZ\\
&=D[x, w] = \left[ Dx, w \right] + \left[ x, Dw \right] \\
&= j \left( \alpha y + \beta Z \right) + d \gamma Z + e \left( \alpha y + \beta Z \right).
\end{align*}
Comparing the coefficients of $y$ gives $b = j + e$, so $e = 2b$. We have then that $D$ in this basis is given by
\begin{equation*}
D = \begin{pmatrix}
Z & y & w & x\\
\hline
0 & a & c & g \\
0 & b & d & h \\
0 & 0 & 2b & i \\
0 & 0 & 0 & -b
\end{pmatrix}.
\end{equation*}
From unimodularity, i.e. $\tr D =0$, we get that $b=0$. Then $D$ is strictly upper triangular, hence nilpotent, and so $\mathfrak{s}$ is nilpotent. This contradicts $\rank(\fs)=1$.
\end{enumerate}
\end{proof}

\section{Non-unimodular rank-one \tliqE\ solvmanifolds}\label{section:non-unimodular}
The non-unimodular case is more delicate, since the vector field $X$ need not be Killing, and so the Ricci tensor is no longer subject to the eigenvalue restrictions of the previous section. This additional freedom produces more examples, but also makes a classification harder to obtain. So, we restrict our attention mainly to rank-one non-unimodular solvmanifolds.

We begin with a lemma that holds for an arbitrary Lie group $G$. It generalizes \cite[Lemma 2.4]{Lim2020locally}, and we will also use part of its proof in proving Theorem \ref{thm:C}.
\begin{lem}\label{lemma B}
Suppose $(G,g,X)$ is a totally left-invariant $m$-quasi-Einstein solution. Then $X$ is Killing, if and only if \begin{equation}\label{eqn:killingcondition}
    -\lambda \tr(\ad_X)-\tr(\mS(\ad_{\mH})\ad_X)=0.
\end{equation}
\end{lem}
\begin{proof}
Consider the orthonormal basis $\{e_i\}$ of the Lie algebra $\fg$ of $G.$
Define the projection of vector fields onto $X$ by
\[
\pi_X(x) = g(X,x) X.
\]
Note that
\[
g(\pi_X(e_i),e_j) = (X^\flat \otimes X^\flat)(e_i,e_j).
\]
Since $X,e_i$ are left invariant, $\cL_Xe_i= [X, e_i].$ Hence 
\begin{align}\label{eqn N80}
\cL_X g(e_i,e_j)
&= -g([X,\,e_i],e_j)-g(e_i,[X,\,e_j])\nonumber \\
&= -g(\operatorname{ad}_X e_i,e_j)-g(e_i,\operatorname{ad}_X e_j) \nonumber \\
&= -g((\operatorname{ad}_X + \operatorname{ad}_X^t)e_i,e_j)
\end{align}

Thus, we may rewrite the quasi-Einstein equation in terms of $(1,1)$-tensors as
\begin{equation}\label{eqn:operator}
    -\mS(\ad_X) - \frac{1}{m}\pi_X 
    = \lambda I - \Ric.
\end{equation}

Using that
\[
\Ric = \mapM - \frac{1}{2}\mapB - \mS(\ad_{\mH}),
\]
equation \eqref{eqn:operator} becomes
\begin{equation}\label{eqn:operator2}
    -\mS(\ad_X) - \frac{1}{m}\pi_X 
    = \lambda I - \mapM  + \frac{1}{2}\mapB + \mS(\ad_{\mH}).
\end{equation}

Multiplying both sides by $\ad_X$ and taking the trace, we obtain
\begin{equation}\label{eqn:trace}
    -\tr(\mS(\ad_X))^2
    - \frac{1}{m}\tr(\ad_X \pi_X)
    = \lambda \tr(\ad_X) 
    - \tr\!\left(\ad_X(\mapM - \tfrac{1}{2}\mapB - \mS(\ad_{\mH}))\right).
\end{equation}
By \cite[Remark 4.1]{lauret2010riccisolitonsolvmanifolds},
\[
\tr(\mapM  \ad_X) = \tr(\mapB \ad_X) = 0.
\]
Hence \eqref{eqn:trace} reduces to
\begin{equation}\label{eqn:final}
   \tr(\mS(\ad_X))^2 
   = -\lambda \tr(\ad_X) -\tr(\mS(\ad_{\mH})\ad_X).
\end{equation}

Finally, $\tr(\mS(\ad_X))^2 = 0$ if and only if $\mS(\ad_X)=0$, which holds if and only if $X$ is Killing.
\end{proof}
Note that in the above lemma, if $G$ is unimodular, $\tr\ad_X=0$ and ${\mH}=0$, then $X$ is Killing.

The next lemma will prove the first part of Theorem \ref{thm:C}.
\begin{lem}\label{lemma 89}
Let $\mathfrak{s}=\mathbb{R}\xi\ltimes_D\mathfrak{n}$ be a rank-one solvmanifold,
where $D=\ad_{\xi}|_{\fn}$ is normal. Suppose that $(\mathfrak{s},g,X)$ is a totally left-invariant $m$-quasi-Einstein metric with $X=\alpha\xi+y,$ where $ \alpha \in \bR$ and $ y\in\mathfrak n.$ Then, $Dy=\frac{2\alpha}{m}\,y$ and $y\in \fz(\fn).$ 
\end{lem}

\begin{proof}
Let $\pi_X(x)=g(X,x)X$ as in the proof of Lemma \ref{lemma B}. Since $\xi\perp\mathfrak n$, for every $x\in\mathfrak n$, equation \eqref{eqn:operator} implies that

\begin{equation}\label{eqn:N12}
g\big((\Ric-\mS(\ad_X)-\frac{1}{m}\pi_X)(\xi),x\big)=0.
\end{equation}
Since $D$ is normal, by \cite{lauret2010riccisolitonsolvmanifolds}, $D^t\in \Der(\fn),$ hence by the proof of \cite[Prop. 4.3]{lauret2010riccisolitonsolvmanifolds}, for all $x\in\fn, \tr(D^t\ad_x)=0.$ Also, since the mean curvature vector $H$ is a scalar multiple of $\xi,$ the Ricci formula \eqref{eq3:uniRicci} gives that $\Ric(\xi,x)=0.$
Moreover,
$$
\pi_X(\xi)=g(X,\xi)X=\alpha X,
$$

and therefore

$$
g(\pi_X\xi,x)
=\alpha g(y,x).
$$
Thus \eqref{eqn:N12} gives
\begin{equation}\label{eqn:N13}
g(\mS(\ad_X)\xi,x)
=-\frac{\alpha}{m}g(y,x),
\qquad x\in\mathfrak n.
\end{equation}

On the other hand,

$$
\ad_X(\xi)
=[\alpha\xi+y,\xi]
=-Dy.
$$

Furthermore, $\ad_X^t(\xi)=0$, since 
$[\fs,\fs]\subset\fn$
and $\xi\perp\mathfrak n$. Consequently,

$$
\mS(\ad_X)\xi
=\frac12\bigl(\ad_X+\ad_X^t\bigr)\xi
=-\frac12Dy.
$$

Substituting this into \eqref{eqn:N13}, we obtain

$$
\frac12g(Dy,x)
=\frac{\alpha}{m}g(y,x)
$$

for every $x\in\mathfrak n$. Hence

$$
g\left(Dy-\frac{2\alpha}{m}y,x\right)=0
$$

for every $x\in\mathfrak n$, and therefore
\begin{equation}\label{eqn N84}
Dy=\frac{2\alpha}{m}y.    
\end{equation}
To prove that $y\in\fz(\fn)$, we compose both sides of \eqref{eqn:operator2} with $\ad_y$ and take the trace. Since $H$ is a multiple of $\xi,$ we have that $\tr(S(\ad_H)\ad_y)=0.$ This gives
\begin{equation}\label{eqn:trace ad y}
\tr\bigl(\mS(\ad_X)\ad_y\bigr)+\frac1m\tr(\pi_X\ad_y)=0.
\end{equation}
To compute the first term, since $\ad_X=\alpha\ad_\xi+\ad_y$,
\[2\tr\bigl(\mS(\ad_X)\ad_y\bigr)= \alpha \tr( D\ad_y) + \alpha \tr (D^t\ad_y) + \tr (\ad_y^2) +\tr (\ad_y\ad^t_y).\]
Since $D,D^t$ are derivations, the first two terms are zero, and the third term is zero since $y\in\fn.$ Hence

\begin{equation}\label{eqn:S term}
\tr\bigl(\mS(\ad_X)\ad_y\bigr)=\frac12\tr(\ad_y^t\ad_y)=\frac12\Bigl(\abs{Dy}^2+\norm{\ad_y|_{\fn}}^2\Bigr)=\frac{2\alpha^2}{m^2}\abs{y}^2+\frac12\norm{\ad_y|_{\fn}}^2 .
\end{equation}
To compute the second term, let $\{e_i\}$ be an orthonormal basis of $\fs$ with $e_1=X/\abs{X}$. Since $\pi_X(x)=g(X,x)X$, we have $\pi_X(e_1)=\abs{X}^2e_1$ and $\pi_X(e_i)=0$ for $i\geq2$, so
\begin{align*}
\tr(\ad_y\pi_X)&=\abs{X}^2g\bigl(\ad_ye_1,e_1\bigr)=g\bigl([y,X],X\bigr)=-\alpha\,g(Dy,\alpha\xi+y)\\
&=-\alpha\,g(Dy,y)= -\frac{2\alpha^2}{m}\abs{y}^2.   
\end{align*}
Hence \eqref{eqn:trace ad y} becomes 
\[\norm{\ad_y|_{\fn}}^2=0,\]
which implies that $y\in \fz(\fn).$ 

Now, when $\alpha=0,$ equation \eqref{eqn N84} implies that $Dy=0,$ hence $y\in\fz(\fs),$ hence $y$ is Killing.
\end{proof}

To determine when $X$ is a gradient field, we observe the following well-known fact that $X$ is gradient when $X\perp \fn.$
\begin{lem}\label{lem:gradient criterion}
Let $(G,g)$ be a Riemannian Lie group with Lie algebra $\fg$ and let $X$ be a left-invariant vector field. Then $X$ is a gradient field if and only if $X\perp[\fg,\fg]$.
\end{lem}
\begin{proof}
Since $G$ is simply connected, $X$ is a gradient field if and only if the $1$-form $X^\flat=g(X,\cdot)$ is closed. For left-invariant vector fields $u,v$, the functions $X^\flat(u)$ and $X^\flat(v)$ are constant, so
\[
dX^\flat(u,v)=u\bigl(X^\flat(v)\bigr)-v\bigl(X^\flat(u)\bigr)-X^\flat([u,v])=-g(X,[u,v]).
\]
Hence $dX^\flat=0$ if and only if $X\perp[\fg,\fg]$.
\end{proof}

\begin{rmk}\label{rmk:gradient cases}
Let $\fs=\bR\xi\ltimes_D\fn$ and $X=\alpha\xi+y$ be as in Theorem \ref{thm:C}. In case (1), $X\in\fz(\fs)$ is a gradient field if and only if $X\perp[\fs,\fs].$ If that happens, $ \fs=\bR X\times \fs',$ where $\fs'$ is a solvable Lie subalgebra of $\fs.$ Since $X$ is Killing, the quasi-Einstein condition forces the Ricci curvature to be constant on $\fs'.$ Hence the solvmanifold is a product of $\bR$ and an Einstein solvmanifold. 

In case (2), we have $X=\alpha\xi$, and $\xi\perp\fn\supseteq[\fs,\fs]$, so $X$ is a gradient field by Lemma \ref{lem:gradient criterion}. These metrics are therefore gradient $m$-quasi-Einstein, which by \cite[Proposition 7.8]{PETERSEN2022101929} implies that $(\fn,g|_{\fn\times \fn})$ is either a nilsoliton, or is a flat space.\\
In case (3), on the other hand,
\[
g\bigl(X,[\xi,y]\bigr)=\frac{2\alpha}{m}\abs{y}^2\neq0,
\]
hence $X$ is not orthogonal to $[\fs,\fs],$ hence $X$ is non-gradient. 
\end{rmk}
Putting these results together, we are now ready to prove Theorem \ref{thm:C}, which for convenience we restate here.
\begin{thm}

Let $(\fs=\bR\xi\ltimes_D\fn,g,X)$ be a rank-one normal totally left-invariant $m$-quasi-Einstein solvmanifold. Let $X=\alpha\xi+y$ with $\alpha\in\bR$ and $y\in\fn$. Then $y$ lies in the center of $\fn$ and satisfies $Dy=\frac{2\alpha}{m}\,y$. 
Moreover:
\begin{enumerate}
\item If $\alpha=0$, then $X$ lies in the center of $\fs$; in particular, $X$ is Killing.
\item If $\alpha\neq0$ and $y=0$, then $X$ is a gradient field and $(\fn,g|_{\fn\times\fn})$ is a nilsoliton.
\item If $\alpha\neq0$ and $y\neq0$, then $X$ is neither Killing nor a gradient field.
\end{enumerate}
\end{thm}
\begin{proof}
To prove (1), taking $\alpha=0$ in Lemma \ref{lemma 89} gives $X=y\in \fz(\fn),$ and $D(X)=0,$ hence $X\in\fz(\fs).$ So, $X$ is Killing.

In (3), $X$ is not Killing because
\[
(\cL_Xg)(\xi,y)=-g([X,\xi],y)-g(\xi,[X,y])=g(Dy,y)=\frac{2\alpha}{m}\abs{y}^2\neq0.
\]
Remark \ref{rmk:gradient cases} completes the rest of the proof.   
\end{proof}
\bibliographystyle{amsalpha}
\bibliography{references} 

\end{document}